\documentclass[12pt,a4paper]{article}
\usepackage{amsmath,amssymb,amsthm}
\usepackage[margin=26mm]{geometry}
\usepackage{tikz}
\usetikzlibrary{arrows.meta,positioning}
\usepackage[font=small,labelfont=bf,labelsep=period]{caption}
\definecolor{citegreen}{HTML}{006338}
\usepackage[unicode,colorlinks=true,linkcolor=black,citecolor=citegreen,urlcolor=black]{hyperref}
\makeatletter
\renewcommand{\@cite}[2]{\textcolor{citegreen}{[#1\if@tempswa , #2\fi]}}
\makeatother
\hypersetup{pdftitle={The inducibility of long cycles},
 pdfauthor={Mei Lu, Haixiang Zhang and Xiamiao Zhao},
 pdfsubject={Induced cycles in graphs and triangle-free graphs}}
\newtheorem{thm}{Theorem}[section]
\newtheorem{prop}[thm]{Proposition}
\newtheorem{lem}[thm]{Lemma}
\newtheorem{conj}{Conjecture}

\DeclareMathOperator{\ind}{ind}
\newcommand{\C}{\mathcal C}
\newcommand{\E}{\mathbb E}
\newcommand{\PP}{\mathbb P}
\newcommand{\one}{\mathbf 1}
\newcommand{\ds}{\mathbin{\triangle}}
\newcommand{\vv}{\mathbf{v}}
\newcommand{\dd}{\,d}
\begin{document}
\begin{center}
  \vspace*{-44.69pt}
  {\LARGE The inducibility of long cycles\par}
  \vspace{17.65pt}
  \renewcommand{\thefootnote}{\fnsymbol{footnote}}%
  {\large
  Mei Lu\footnote{Email: \href{mailto:lumei@tsinghua.edu.cn}{\texttt{lumei@tsinghua.edu.cn}}.}\quad
  Haixiang Zhang\footnote{Email: \href{mailto:zhang-hx22@mails.tsinghua.edu.cn}{\texttt{zhang-hx22@mails.tsinghua.edu.cn}}.}\quad
  Xiamiao Zhao\footnote{Email: \href{mailto:zxm23@mails.tsinghua.edu.cn}{\texttt{zxm23@mails.tsinghua.edu.cn}}.}\par}
  \vspace{10.6pt}
  {\small Department of Mathematical Sciences, Tsinghua University, Beijing 100084, China\par}
\end{center}

\begin{abstract}
Pippenger and Golumbic conjectured that the inducibility of $C_k$ is
$k!/(k^k-k)$ for every $k\ge 5$. We prove this conjecture for all
sufficiently large $k$. For each such $k$ and every $n\ge 1$, an
$n$-vertex graph contains at most $(n^k-n)/(k^k-k)$ induced copies
of $C_k$. For the same range of $k$, we prove the bound $(n/k)^k$
conjectured by Grzesik and Kielak for triangle-free graphs. We
characterize equality in both bounds. To recover the parts of a
weighted extremal graph, we study which vertices can replace a given
vertex on a random induced cycle. The key step counts pairs of
possible successors according to their first neighbors along a path.
\end{abstract}

\section{Introduction}\label{sec:1}

How many $k$-vertex subsets of an $n$-vertex graph can induce a cycle?
We study this question for arbitrary graphs and for triangle-free graphs.

All graphs considered in this paper are finite and simple. For a graph
$G$ and an integer $k\ge 3$, let $N_k(G)$ denote the number of
$k$-vertex subsets of $G$ that induce a cycle. The \emph{inducibility}
of $C_k$ is
\[
 \ind(C_k)=\lim_{n\to\infty}\max_{|V(G)|=n}
             \frac{N_k(G)}{\binom nk}.
\]
We write $\ind_{K_3}(C_k)$ for the corresponding limit over triangle-free
graphs. Both limits exist. Indeed, for $n>k$, each induced $k$-cycle
survives exactly $n-k$ of the $n$ possible vertex deletions. Since
$\binom{n-1}k=\frac{n-k}{n}\binom nk$, the average density after
deleting one vertex equals the original density. Thus both sequences
of maxima are nonincreasing.

In a \emph{blow-up} of $C_k$, we replace the vertices by nonempty
independent sets in cyclic order. We put all edges between consecutive
sets and no edges between other sets. For $k\ge 5$, taking all sets of
size $m$ gives a triangle-free graph with at least $m^k$ induced
$k$-cycles, one for each choice of a vertex from every set. Dividing by
$\binom{km}k$ and letting $m\to\infty$ gives $\ind_{K_3}(C_k)\ge k!/k^k$.

For general graphs we may repeat the construction inside each part.
In a \emph{balanced iterated blow-up} of a graph $H$ on $h\ge 2$
vertices, we split a set of size at least $h$ into $h$ parts indexed
by $V(H)$, with sizes differing by at most one. Between distinct parts
we put all edges or no edges according to adjacency in $H$. We repeat
this rule inside each part, allowing arbitrary graphs on sets of fewer
than $h$ vertices. For $H=C_k$ and $n=k^r$, all splits are equal and
the construction ends in singletons after $r$ rounds. We call this the
\emph{$r$-fold iterated balanced blow-up} of $C_k$, with a single vertex
for $r=0$. It gives $\ind(C_k)\ge k!/(k^k-k)$, as we show in
Section~\ref{sec:2}.

Pippenger and Golumbic~\cite{b14} introduced inducibility and made the
following conjecture.

\begin{conj}\label{conj:1}
For every integer $k\ge 5$, we have $\ind(C_k)=k!/(k^k-k)$.
\end{conj}

\newpage
Balogh, Hu, Lidický and Pfender~\cite{b1} proved Conjecture~\ref{conj:1}
for $k=5$. Lidický, Mattes and Pfender~\cite{b13} then determined the
maximum number of induced pentagons for every $n$. Whenever the
recursion for $C_5$ reaches a set of eight vertices, one may also use
the Möbius ladder or its complement on that set. For $k=6$, Brandt,
Lidický and Pfender proved Conjecture~\ref{conj:1}, as recorded in
Brandt's thesis~\cite[Section~3.2]{b3} and in~\cite[Section~1]{b2}.

Pippenger and Golumbic~\cite{b14} also asked whether
$\ind(C_k)=(1+o(1))k!/k^k$ as $k\to\infty$. Their upper bound
$2k!/(k(k-1)^{k-1})$ is $(2e+o(1))k!/k^k$. Hefetz and
Tyomkyn~\cite{b11} reduced the factor to $128e/81$ for $k\ge 6$.
Král', Norin and Volec~\cite{b12} proved that $N_k(G)\le 2(n/k)^k$
for every $n$-vertex graph $G$ and every $k\ge 5$. They attribute the
earlier factor $e$ to Pfender and Phillips (private communication).
For related problems on oriented cycles and on graphs with a prescribed
number of edges, see~\cite[Chapter~3]{b5} and~\cite{b15}, respectively.

Our first result proves Conjecture~\ref{conj:1} for all sufficiently
large $k$ and determines when equality holds in the finite bound.

\begin{thm}\label{res:1.1}
There exists an integer $k_0$ such that for all $k\ge k_0$ and $n\ge 1$,
every $n$-vertex graph $G$ satisfies
\[
 N_k(G)\le \frac{n^k-n}{k^k-k}.
\]
Equality holds if and only if $n=k^r$ for some integer $r\ge 0$ and
$G$ is the $r$-fold iterated balanced blow-up of $C_k$. In particular,
$\ind(C_k)=k!/(k^k-k)$ for $k\ge k_0$.
\end{thm}

When $n$ is not a power of $k$, the inequality in Theorem~\ref{res:1.1}
is strict. The exact maximum in this case remains open in general.
For almost all graphs $H$ on $h$ vertices, Yuster~\cite{b16} showed
that balanced iterated blow-ups of $H$ maximize the number of induced
copies of $H$ for $n\le 2^{\sqrt h}$. Fox, Sauermann and
Wei~\cite[Section~1]{b7} report that Fox, Huang and Lee obtained the
corresponding result for all $n$. The main results of~\cite{b7} concern
random Cayley graphs of abelian groups with a few vertices deleted.

In a triangle-free graph every pentagon is induced. Grzesik~\cite{b8}
and, independently, Hatami, Hladký, Král', Norine and
Razborov~\cite{b10} proved that such a graph has at most $(n/5)^5$
pentagons. For odd $k\ge 7$, Grzesik and Kielak~\cite{b9} proved the
bound $(n/k)^k$ for $k$-cycles in graphs with no shorter odd cycle.
Each such $k$-cycle is induced, since a chord would give a shorter odd
cycle.

Grzesik and Kielak~\cite[Conjecture~1]{b9} proposed the following
bound for both parities of $k$.

\begin{conj}\label{conj:2}
For every integer $k\ge 5$, every triangle-free graph $G$ on $n$
vertices satisfies $N_k(G)\le(n/k)^k$.
\end{conj}

Burgher~\cite[Corollary~27]{b4} determined $\ind_{K_3}(C_k)$ for
$8\le k\le 11$. We prove Conjecture~\ref{conj:2} for all sufficiently
large $k$ and characterize equality.

\begin{thm}\label{res:1.2}
For all sufficiently large $k$ and all $n\ge 1$, every triangle-free
graph $G$ on $n$ vertices satisfies
\[
 N_k(G)\le(n/k)^k.
\]
Equality holds if and only if $k$ divides $n$ and $G$ is a blow-up
of $C_k$ with all parts of size $n/k$. In particular,
$\ind_{K_3}(C_k)=k!/k^k$ for all sufficiently large $k$.
\end{thm}

We reduce both theorems to a single statement about weighted graphs
in Section~\ref{sec:2}. Sections~\ref{sec:3}--\ref{sec:5} prove this
statement.

\section{Preliminaries and notation}\label{sec:2}
\subsection{Weighted cycles and substitution}\label{sub:2.1}

We first show how a partition of a weighted extremal graph yields both
bounds and their equality cases.

Throughout the rest of the paper, $k\ge 5$. Write $V=V(G)$ and let
$N(x)$ be the open neighborhood of $x$ in $G$. Give each vertex $x$
a weight $a_x\ge 0$. For $B\subseteq V$ set
$\mu(B)=\sum_{x\in B}a_x$ and $d(x)=\mu(N(x))$. Write
$\int_B f\dd\mu=\sum_{x\in B}a_x f(x)$ and let $\one_D$ denote
the indicator of a set or event $D$. Set
\[
 \C_k(G)=\{C\subseteq V:G[C]\simeq C_k\},\qquad
 F=F(G,a)=\sum_{C\in\C_k(G)}\prod_{x\in C}a_x.
\]
We normalize the weights by $\mu(V)=k$, and a single cycle with all
weights one has weight one. For uniform weights on $n$ vertices we
have $F=(k/n)^k N_k(G)$.

A set $B$ is a \emph{module} if every vertex outside $B$ is adjacent
to all or none of the vertices in $B$. A module $B$ is \emph{proper} if $B\ne V$.
A graph is \emph{prime} if
every proper module has size at most one.

Clearly, the cycle $C_k$ is prime and remains prime after adding one edge or
deleting one edge. We will use the stronger assertion in
Section~\ref{sec:5}.

A substitution into $C_k$ is a graph with a partition into nonempty
sets $V_0,\ldots,V_{k-1}$ such that between distinct parts $V_i,V_j$
all edges are present if $j=i\pm 1$ modulo $k$ and no edges are present
otherwise. Edges inside the parts are arbitrary. Since each part is
a module, its intersection with an induced cycle is a module of that
cycle. Hence every induced $k$-cycle lies in one part or has one vertex
in each part. Conversely, each choice of one vertex from every part
gives an induced $k$-cycle.

Set $G_0=K_1$. For $r\ge 0$, form $G_{r+1}$ by replacing each vertex
of $C_k$ with a copy of $G_r$. Join every vertex of each copy to every
vertex of the two neighboring copies and add no other edges between
copies. Thus $G_r$ is the $r$-fold iterated balanced blow-up of $C_k$
and has $k^r$ vertices. Let $f_r=N_k(G_r)$.
The two types of cycles give $f_0=0$ and
$f_{r+1}=(k^r)^k+kf_r$. Hence
\[
 f_r=\frac{(k^r)^k-k^r}{k^k-k}.
\]
Dividing by $\binom{k^r}k$ and letting $r\to\infty$ gives the lower
bound in Conjecture~\ref{conj:1} for every $k\ge 5$.

The same calculation explains the finite bound in Theorem~\ref{res:1.1}.
Take any graph $G$ on $n\ge 2$ vertices and use $G$ in place of $C_k$
at each round. Let $g_r$ count the induced $k$-cycles after $r$ rounds.
By primeness of $C_k$, an induced $k$-cycle meeting more than one part
projects to an induced $k$-cycle in $G$. Hence $g_0=0$ and
$g_{r+1}=N_k(G)n^{rk}+ng_r$. Thus $g_r=N_k(G)(n^{rk}-n^r)/(n^k-n)$, and
\[
 \ind(C_k)\ge\lim_{r\to\infty}\frac{g_r}{\binom{n^r}k}
 =\frac{k!\,N_k(G)}{n^k-n}.
\]
Hence the conjectured density alone implies the numerical bound. The
weighted argument below also determines all cases of equality.

There is also a counting interpretation of the weights. If $a_x=m_x/d$
with $d$ a positive integer and the $m_x$ nonnegative integers, replace
each $x$ by an independent set of $m_x$ vertices and join the sets
according to $G$. Each set is an independent module, so an induced
$k$-cycle uses at most one vertex from each set. Thus the enlarged
graph contains exactly $d^k F$ induced $k$-cycles.

Fix $n\ge k$. We maximize $F$ over all graphs on at most $n$ vertices
with nonnegative weights of total mass $k$. We also consider the same
problem restricted to triangle-free graphs. Both maxima exist since
there are finitely many graphs up to isomorphism and for each graph
the weight simplex is compact. We delete vertices of weight zero and
call the resulting weighted graph a \emph{maximizer}. In either problem
$F\ge 1$ at a maximizer, by taking $C_k$ with all weights one.

The next proposition gives the partition needed for both counts. We
prove it in Sections~\ref{sec:3}--\ref{sec:5}.

\begin{prop}\label{res:2.1}
There exists an integer $k_0$ such that the following holds for all
$k\ge k_0$ and $n\ge k$. Let $(G,a)$ maximize $F$ over graphs on at
most $n$ vertices with nonnegative vertex weights of total mass $k$,
either without restriction or subject to $G$ being triangle-free.
After deleting the vertices of weight zero, the remaining graph is a
substitution into $C_k$. More precisely, its vertex set admits a
partition into nonempty sets $V_0,\ldots,V_{k-1}$ such that, for
$i\ne j$, every vertex of $V_i$ is adjacent to every vertex of $V_j$
if $j\equiv i\pm1\pmod k$, and there are no edges between $V_i$ and
$V_j$ otherwise.
\end{prop}

\begin{proof}[Proof of Theorem~\ref{res:1.1} assuming Proposition~\ref{res:2.1}]
Fix $k$ large enough that Proposition~\ref{res:2.1} holds for every
$n\ge k$. We prove by induction on $n\ge 1$
that every weighted graph on at most $n$ vertices with total mass $k$
satisfies
\begin{equation}\label{eq:1}
 F\le \frac{k^k}{k^k-k}(1-n^{1-k}).
\end{equation}
This holds for $n<k$ since $F=0$. For $n\ge k$ take a maximizer in
the unrestricted problem and the partition in Proposition~\ref{res:2.1}.
Let $n_i=|V_i|$ and $p_i=\mu(V_i)/k$. Each $p_i$ is positive and
$n_i<n$. Inside $V_i$, multiply the weights by $1/p_i$ to restore
total mass $k$ and apply the induction hypothesis. Counting the two
types of cycles gives
\[
 F\le k^k\prod_i p_i+\frac{k^k}{k^k-k}\sum_i p_i^k(1-n_i^{1-k}).
\]
Here the first term counts the choices of one vertex from each part.
The factors $p_i^k$ undo the rescaling within each part.

To compare these two contributions, index the terms of $(\sum_i p_i)^k$
by words of length $k$ on the $k$ part indices. In this expansion the
$k$ constant words give $\sum_i p_i^k$. By symmetry, each index occurs
equally often across the remaining $k^k-k$ words. There are $k(k^k-k)$
letters in total in these words, so the product of their terms is
$(\prod_i p_i)^{k^k-k}$. By the arithmetic-geometric mean inequality,
\[
 \left(\sum_i p_i\right)^k-\sum_i p_i^k\ge (k^k-k)\prod_i p_i.
\]
Write $m=\sum_i n_i$. Applying Jensen's inequality to $t^k$ with weights
$n_i/m$ gives
\[
 \sum_i p_i^k n_i^{1-k}=\sum_i n_i(p_i/n_i)^k
 \ge m\left(\sum_i\frac{n_i}{m}\frac{p_i}{n_i}\right)^k
 =m^{1-k}\ge n^{1-k}.
\]
Since $\sum_i p_i=1$, we obtain
\[
 F\le \frac{k^k}{k^k-k}\left(1-\sum_i p_i^k+\sum_i p_i^k-n^{1-k}\right)
 =\frac{k^k}{k^k-k}(1-n^{1-k}).
\]
This proves~\eqref{eq:1}. With $a_x=k/n$ it gives
\[
 N_k(G)\le\left(\frac{n}{k}\right)^k\frac{k^k}{k^k-k}(1-n^{1-k})
 =\frac{n^k-n}{k^k-k}.
\]

Suppose $n\ge k$ and an $n$-vertex graph attains equality in
Theorem~\ref{res:1.1}. The uniform weights give a maximizer
by~\eqref{eq:1}. Equality in the arithmetic-geometric mean inequality
forces $p_i^{k-1}p_j=p_j^{k-1}p_i$ for each $i\ne j$. Hence $p_i=1/k$
for all $i$, and uniformity gives $n_i=n/k$. Since every $p_i^k$
is positive, equality must hold in each application of the induction
hypothesis. For $x\in V_i$ the rescaled weight is $a_x/p_i=k/n_i$,
so each part also attains equality in the unweighted bound. For $n<k$
equality is possible only at $n=1$. Recursion now gives precisely the
graphs in Theorem~\ref{res:1.1}. Conversely, the formula for $f_r$
shows that each such graph attains equality. Taking the limit along
powers of $k$ proves the assertion about inducibility.
\end{proof}

\begin{proof}[Proof of Theorem~\ref{res:1.2} assuming Proposition~\ref{res:2.1}]
Fix $k$ as above. For $n<k$ the bound is strict. For $n\ge k$ each part
of a triangle-free maximizer is independent, since any two of its
vertices have a common neighbor in the next part. Thus
$F=\prod_i\mu(V_i)\le 1$, with equality precisely when every part has
mass one. Uniform weights give the desired bound. If equality holds,
the uniform weights attain the maximum, so the parts have size $n/k$.
Conversely, a blow-up with equal parts attains the bound. Taking the
limit along multiples of $k$ proves the inducibility formula.
\end{proof}

\subsection{Cycles containing prescribed vertices}\label{sub:2.2}

We count completions of a few fixed vertices to estimate sampling probabilities and to
compare the effects of changing one adjacency.

Fix a maximizer in either problem. Throughout the proof of Proposition~\ref{res:2.1}, the
estimates as $k\to\infty$ are uniform in $n\ge k$, the choice of maximizer and any bounded
number of prescribed vertices. In particular, we require no uniform positive lower bound
on the vertex weights. For $S\subseteq V$ with $1\le |S|<k$ set
\[
 L_S=\sum_{\substack{C\in\C_k(G)\\ S\subseteq C}}\prod_{v\in C\setminus S}a_v.
\]
We call $L_S$ the link of $S$. We write $L_S(B)$ if the sum is restricted to cycles with $C\setminus S\subseteq B$.

Varying the weights gives a bound in terms of the mass still available for the remaining
vertices of the cycle.

\begin{lem}\label{res:2.2}
For every $x\in V$ we have $L_{\{x\}}=F$ and $d(x)<5$. If $|S|=s$, $1\le s<k$,
and $B\subseteq V\setminus S$, then
\[
 L_S(B)\le F\left(\frac{\mu(B)}{k-s}\right)^{k-s}.
\]
In particular, $L_S\le e^s F$.
\end{lem}

\newpage
\begin{proof}
Move weight $t$ from $y$ to $x$, where $x\ne y$. Counting cycles according to whether
they contain one or both vertices, the change in $F$ is exactly
\[
 t\bigl(L_{\{x\}}-L_{\{y\}}\bigr)-t^2 L_{\{x,y\}}.
\]
Both signs of a sufficiently small $t$ are allowed. The coefficient of $t$ must therefore vanish.
Counting each cycle at each of its vertices gives $\sum_x a_x L_{\{x\}}=kF$. Since $\sum_x a_x=k$, the
common value is $F$.

Give the vertices outside $S$ arbitrary nonnegative weights $b_v$ of total mass $m>0$.
Give each vertex of $S$ weight one and multiply each $b_v$ by $(k-s)/m$. These new weights
sum to $k$. Counting just the cycles containing $S$ under the new weights gives at most $F$.
Dividing by $((k-s)/m)^{k-s}$ gives
\[
 \sum_{\substack{C\in\C_k(G)\\ C\supseteq S}}\prod_{v\in C\setminus S}b_v
 \le F\left(\frac{m}{k-s}\right)^{k-s}.
\]
The case $m=0$ is immediate. Taking $b_v=a_v\one_{\{v\in B\}}$ gives the link bound. In particular,
with $B=V\setminus S$ we have
\[
 L_S\le F\left(1+\frac{s}{k-s}\right)^{k-s}\le e^s F.
\]

Now take $S=\{x\}$ and halve the weights of the neighbors of $x$, leaving the other
weights outside $S$ unchanged. Each cycle through $x$ uses exactly two of these neighbors.
Thus
\[
 \frac F4\le F\left(\frac{k-a_x-d(x)/2}{k-1}\right)^{k-1}
 \le F\exp(1-a_x-d(x)/2).
\]
Dividing by $F$ and taking logarithms gives $d(x)\le 2(1-a_x+\log 4)<5$.
\end{proof}

Choose an induced $k$-cycle $C$ with probability $\prod_{x\in C}a_x/F$, then choose a starting
vertex and a direction uniformly. Write $\vv=(v_0,\ldots,v_{k-1})$ for the ordered cycle and $C$
for its vertex set. Let $\sigma$ denote the law of $\vv$ and, when the order is irrelevant, the induced
law of $C$. Indices are taken modulo $k$. For $1\le |S|<k$ the probability of containing $S$
is $(\prod_{x\in S}a_x)L_S/F$. By Lemma~\ref{res:2.2} and the uniform choice of the starting vertex,
\begin{equation}\label{eq:2}
 \PP(x\in C)=a_x,\qquad \PP(v_i=x)=a_x/k,\qquad
 \PP(S\subseteq C)\le e^{|S|}\prod_{x\in S}a_x\quad (|S|<k).
\end{equation}
In particular, $0<a_x\le 1$. Let $\sigma_x$ be the law of $\vv$ conditional on $x\in C$. Without
a subscript, $\PP$ and $\E$ refer to $\sigma$ together with any additional random choices specified
below.

\newpage
\subsection{Replacements}\label{sub:2.3}

Our first approximation to a part is the set of possible replacements for one vertex of a
random cycle.

For each $i$, let $S_i$ be the set of vertices that can replace $v_i$ to give an induced $k$-cycle
in the same order. We allow $v_i$ itself and exclude every other vertex of $C$. Set $s_i=\mu(S_i)$
(Figure~\ref{fig:1}). Then $s_i\le d(v_{i-1})<5$.

\begin{figure}[!ht]
\centering
\begin{minipage}[c]{.46\linewidth}
\centering
\begin{tikzpicture}[font=\small,line cap=round,line join=round,line width=.68pt,
   fixed/.style={circle,draw,fill=black,line width=.5pt,inner sep=0pt,minimum size=4pt},
   open/.style={circle,draw,fill=white,line width=.88pt,inner sep=0pt,minimum size=5.6pt}]
 \coordinate (a) at (-2.44,0);
 \coordinate (b) at (2.44,0);
 \draw (a)--(0,.92)--(b) (a)--(0,0)--(b) (a)--(0,-.92)--(b);
 \draw[line width=1pt] (a)--(-2.25,-1.12)--(-1.30,-1.90)--(0,-2.16)
     --(1.30,-1.90)--(2.25,-1.12)--(b);
 \foreach \p in {(-2.25,-1.12),(-1.30,-1.90),(0,-2.16),(1.30,-1.90),(2.25,-1.12)}
    \node[fixed] at \p {};
 \node[fixed] at (a) {};
 \node[fixed] at (b) {};
 \node[left=.25pt] at (a) {$v_{-1}$};
 \node[right=.25pt] at (b) {$v_1$};
 \foreach \h/\lab in {.92/x,0/v_0,-.92/y}{
   \node[open] at (0,\h) {};
   \node[above=1.24pt] at (0,\h) {$\lab$};
 }
\end{tikzpicture}
\end{minipage}\hfill
\begin{minipage}[c]{.515\linewidth}
\small\raggedright
\refstepcounter{figure}\label{fig:1}%
\textbf{Figure~\thefigure. Replacing $v_0$.} Each open vertex is
adjacent to both ends of the fixed path and to
none of its interior vertices. Any one of them
completes an induced eight-cycle. Thus
$S_0=\{x,v_0,y\}$ and $s_0=\mu(S_0)=a_x+a_{v_0}+a_y$.
\end{minipage}
\end{figure}

The \emph{trace} of $x$ on $\vv$ is the set of indices $j$ for which $xv_j$ is an edge. To replace $v_i$, the
vertex $x$ must have the prescribed adjacencies at all positions except $i$. Thus the two
possible traces are
\[
 \{i-1,i+1\}\quad\text{or}\quad \{i-1,i,i+1\}.
\]
Call these traces \emph{legal} for $i$. Legal traces for distinct positions differ in at least two
entries, since any two positions have at least two distinguishing neighbors outside the
pair. Thus $v_j$ has a legal trace only for $j$. It follows that $x\in S_i$ if and only if its trace
is legal for $i$, and the $S_i$ are disjoint. We say that $x$ is \emph{assigned} to $i$ if $x\in S_i$, and write
$U=V\setminus\bigcup_i S_i$ for the set of unassigned vertices.

Given all positions except $i$, the weight of the completion with $v_i=y$ is proportional
to $a_y$ for $y\in S_i$. Thus
\[
 \PP(v_i=y\mid (v_j)_{j\ne i})=\frac{a_y}{s_i}\one_{\{y\in S_i\}}.
\]
If we choose $v_i$ afresh from this law, the old and new values are conditionally independent
with the same distribution. Hence we may interchange the two ordered cycles in any
count of such replacements. The set $S_i$ itself is unchanged.

\subsection*{Proof strategy}

In a blow-up of $C_k$, fix all but one vertex of an induced $k$-cycle meeting every part.
The possible replacements for the remaining vertex form exactly its part. We use this
observation to recover the parts of a maximizer.

In Section~\ref{sec:3} we adapt the sequential count of Král’, Norin and Volec~\cite{b12} to vertex
weights. Two choices for the next vertex may have many completions but few in common.
We compare their candidate sets for the following step. Grouping ordered pairs by their
first neighbors along the path shows that the symmetric difference of these sets has small
expected mass. This gives $\E|s_0-1|=o(1)$.

By rotation, $\E\mu(U)=o(k)$. A vertex of small weight could still be unassigned with
high probability. In Section~\ref{sec:4} we choose a starting edge on most cycles and extend
a path from both ends, leaving a prescribed vertex until last whenever it occurs. Its
weight then cancels from the conditional count. In Section~\ref{sec:5} we recover the parts from
neighborhoods. Correcting any wrong adjacency between parts then increases $F$.

\section{Replacing a random vertex}\label{sec:3}

When every part of a blow-up has mass one, so does each replacement set. We first
prove an approximate form of this statement for a maximizer.

\begin{prop}\label{res:3.1}
We have $\E|s_0-1|=O(k^{-1/12})$ and $\E\mu(U)=O(k^{11/12})$.
\end{prop}

Suppose we have seen a segment ending at $v_{-1}$. Let $P$ be the conditional law of $v_0$
given this segment. Draw $\alpha$ from $P$ independently of the rest of the cycle given the
segment. We want to replace $v_0$ by $\alpha$ while fixing all other positions. If a candidate set
$A_0$ determined by the segment contains $S_0$, then
\[
 |s_0-1|\le \|P-\mu\vert_{A_0}\|_1+1-P(S_0).
\]
Indeed, $s_0=\mu\vert_{A_0}(S_0)$, so the first term bounds $|s_0-P(S_0)|$. Here $\|\cdot\|_1$ is the sum of
absolute values over $V$, and $\mu\vert_{A_0}$ is the restriction of $\mu$ without normalization. We first
find a segment for which this term is small in expectation. To bound the second term
we compare the possible successors of $v_0$ and $\alpha$.

\subsection{Extending a segment}\label{sub:3.1}

Following a path gives an additive bound on the masses of the candidate sets. We shall
compare it with a product obtained by counting completions of the path.

For a segment of $\ell$ vertices, $1\le\ell\le k-2$, define its candidate set by
\[
 A(v_0,\ldots,v_{\ell-1})=N(v_{\ell-1})\setminus\bigcup_{i=0}^{\ell-2}N(v_i).
\]
Write $A=A(v_0,\ldots,v_{\ell-1})$ when the segment is clear. Membership in $A$ tests only
adjacencies to the segment. A candidate need not admit a completion and may even
belong to the segment. The next vertex $v_\ell$ belongs to $A$. Once a vertex belongs to such
a set, its edge to $v_{\ell-1}$ excludes it at every later step up to $k-2$. Thus these $k-2$ sets
are disjoint. We treat the closing step separately, as $v_{k-1}$ must also be adjacent to $v_0$.

For instance, in a blow-up, if $v_0,v_1$ lie in parts $0,1$, then $A(v_0,v_1)$ consists of parts
$0,2$. Only part $2$ can supply $v_2$, since an induced $k$-cycle must use every part once.

Let $P_\ell$ be the conditional law of $v_\ell$ given the segment. Every replacement gives a
completion, and every completion uses a candidate. Since all vertex weights are positive,
$S_\ell\subseteq\operatorname{supp}P_\ell\subseteq A$. Both inclusions can be strict outside the extremal setting (Figure~\ref{fig:2}).

\begin{figure}[!ht]
\centering
\begin{minipage}[c]{.46\linewidth}
\centering
\begin{tikzpicture}[line join=round,line cap=round,font=\small,
  dot/.style={draw,fill=black,line width=.5pt},
  ring/.style={draw,fill=white,line width=.88pt}]
  \coordinate (v0) at (0,0);
  \coordinate (v1) at (1.92,0);
  \coordinate (v2) at (3.84,0);
  \coordinate (z) at (5.2,0);
  \draw[line width=1pt] (v0)--(v1)--(v2);
  \draw[line width=.68pt] (v2)--(z);
  \foreach \sign/\a/\b/\c/\side in {1/t/r/p/above,-1/w/s/q/below}{
    \coordinate (a) at (.54,\sign*.91);
    \coordinate (b) at (1.92,\sign*1.09);
    \coordinate (c) at (3.30,\sign*.91);
    \draw[line width=.68pt] (v0)--(a)--(b)--(c)--(v2);
    \path[dot] (a) circle (2pt) node[\side=0.34pt] {$\a$};
    \path[dot] (b) circle (2pt) node[\side=0.34pt] {$\b$};
    \path[ring] (c) circle (2.8pt) node[\side=1.14pt] {$\c$};
  }
  \path[dot] (v0) circle (2pt) node[left=0.34pt] {$v_0$};
  \path[dot] (v1) circle (2pt) node[below=0.34pt] {$v_1$};
  \path[dot] (v2) circle (2pt) node[below right=-0.026pt] {$v_2$};
  \path[ring] (z) circle (2.8pt) node[right=1.14pt] {$z$};
\end{tikzpicture}
\end{minipage}\hfill
\begin{minipage}[c]{.515\linewidth}
\small\raggedright
\refstepcounter{figure}\label{fig:2}%
\textbf{Figure~\thefigure. Three tests for the next vertex.}
In the graph shown, $p,q,z$ are candidates after
$v_0,v_1,v_2$. The leaf $z$ lies on no cycle. Both $p$
and $q$ lead to an induced six-cycle, but only $p$
preserves the final two vertices $r,t$ of the upper
cycle.
\end{minipage}
\end{figure}

To compare the law of the next vertex with the weights of the candidates, set
\[
 X_\ell=\|P_\ell-\mu\vert_A\|_1=\sum_{x\in A}|P_\ell(x)-a_x|,
 \qquad b_\ell=\E X_\ell.
\]
By the triangle inequality $|1-\mu(A)|\le X_\ell$. Set $E_0=V\setminus\bigcup_{i=0}^{k-1}N(v_i)$, the set of vertices
with no neighbor on the cycle.

\newpage
The next estimate gives a long interval of steps on which the total error in this
approximation is small.

\begin{lem}\label{res:3.2}
We have $\sum_{\ell=1}^{k-2}b_\ell^2\le24$ and $\E\mu(E_0)\le2$.
\end{lem}

\begin{proof}
Let $c_\ell$ be the total weight of all ordered completions of $(v_0,\ldots,v_{\ell-1})$, counting
only the weights of the vertices still to be chosen. Thus $c_k=1$. The completions with
next vertex $v_\ell$ have total weight $a_{v_\ell}c_{\ell+1}$. Along the sampled cycle $P_\ell(v_\ell)>0$, so we may
set
\[
 r_\ell=\frac{a_{v_\ell}}{P_\ell(v_\ell)}=\frac{c_\ell}{c_{\ell+1}}
 \qquad (1\le\ell\le k-1),
\]
where $P_{k-1}$ denotes the conditional law at the closing step. Each cycle through $v_0$ can
be read in two directions, whence $c_1=2L_{\{v_0\}}=2F$ by Lemma~\ref{res:2.2}. At the last step the
possible completions are precisely $S_{k-1}$, so $r_{k-1}=s_{k-1}$. It follows for every ordered cycle
that
\[
 \prod_{\ell=1}^{k-1}r_\ell=\frac{c_1}{c_k}=2F\ge1.
\]
By the arithmetic-geometric mean inequality applied to the square roots, $\sum_{\ell=1}^{k-1}\sqrt{r_\ell}\ge
k-1$. Removing the closing step gives
\begin{equation}\label{eq:3}
 \sum_{\ell=1}^{k-2}\sqrt{r_\ell}\ge k-1-\sqrt{s_{k-1}}.
\end{equation}

For $\ell\le k-2$, the conditional mean of $r_\ell$ is the mass of the candidates admitting a
completion. To account also for the other candidates, set $q_\ell=\mu(A)$ and
\[
 D_\ell=\sum_{x\in A}\big(\sqrt{P_\ell(x)}-\sqrt{a_x}\big)^2.
\]
Given the segment, the mixed term satisfies
\[
 \E[\sqrt{r_\ell}\mid v_0,\ldots,v_{\ell-1}]
 =\sum_{x:P_\ell(x)>0}P_\ell(x)\sqrt{\frac{a_x}{P_\ell(x)}}
 =\sum_{x\in A}\sqrt{a_xP_\ell(x)}.
\]
Thus $D_\ell$ is the conditional mean of $(\sqrt{r_\ell}-1)^2$ plus the mass of the candidates with
$P_\ell(x)=0$. Expanding the square and taking expectations gives
\[
 \E D_\ell=1+\E q_\ell-2\E\sqrt{r_\ell}.
\]
The disjoint sets of choices avoid $E_0$, so that $\sum_{\ell=1}^{k-2}q_\ell+\mu(E_0)\le k$. Summing the last
equality and using~\eqref{eq:3} yields
\[
 \begin{aligned}
 \sum_{\ell=1}^{k-2}\E D_\ell+\E\mu(E_0)
 &\le(k-2)+k-2\E\sum_{\ell=1}^{k-2}\sqrt{r_\ell}\\
 &\le2\E\sqrt{s_{k-1}}\le2.
 \end{aligned}
\]
For the last inequality, $\sum_i s_i\le k$ by disjointness of the replacement sets. By rotation
$\E s_{k-1}\le1$, and $2\sqrt{s_{k-1}}\le1+s_{k-1}$.

Finally we pass from the sum of squares to $b_\ell$. Factoring the difference of the two
masses and using Cauchy--Schwarz gives
\[
 \begin{aligned}
 X_\ell^2&=\left(\sum_{x\in A}\big|\sqrt{P_\ell(x)}-\sqrt{a_x}\big|
                    \big(\sqrt{P_\ell(x)}+\sqrt{a_x}\big)\right)^2\\
 &\le D_\ell\sum_{x\in A}\big(\sqrt{P_\ell(x)}+\sqrt{a_x}\big)^2\\
 &\le 2D_\ell\sum_{x\in A}(P_\ell(x)+a_x)=2(1+q_\ell)D_\ell\le12D_\ell.
 \end{aligned}
\]
Here $(u+v)^2\le2(u^2+v^2)$ and $q_\ell\le d(v_{\ell-1})<5$. For each fixed $\ell$, Jensen's inequality
for $t^2$ gives
\[
 b_\ell^2=(\E X_\ell)^2\le\E X_\ell^2\le12\E D_\ell.
\]
Consequently $\sum_{\ell=1}^{k-2}b_\ell^2\le12\sum_{\ell=1}^{k-2}\E D_\ell\le24$. The bound for $E_0$ follows from the same
estimate on the nonnegative terms.
\end{proof}

We will use two segments ending at $v_{-1}$. The longer one tests all but $M-1$ of
the required adjacencies of $\alpha$. The shorter one lets us test the remaining positions
successively. To track the errors, set $\varepsilon=k^{-1/6}$ for the rest of this section. For the fixed
maximizer, choose integers $k^{1/3}\le M\le2k^{1/3}$ and $k/3\le L\le k/2$ before sampling the
cycle, so that
\begin{equation}\label{eq:4}
 \sum_{j=0}^{M+1}b_{L+j}+b_{k-M}+b_{k-M+1}=O(\varepsilon).
\end{equation}
For large $k$, we have $M\ge3$ and $L+M+1\le k-2$, so all terms are in range. First
average $b_{k-M}+b_{k-M+1}$ over the $\Theta(k^{1/3})$ possible values of $M$. Each term occurs at
most twice. By Cauchy--Schwarz and Lemma~\ref{res:3.2}, the sum is $O(k^{1/6})$, so the average is
$O(k^{-1/6})$. Fix an $M$ attaining at most this average. Now average $\sum_{j=0}^{M+1}b_{L+j}$ over $L$.
Each term occurs at most $M+2$ times. Since $\sum_{\ell=1}^{k-2}b_\ell\le\sqrt{24(k-2)}$, this average is
$O(M/\sqrt{k})=O(k^{-1/6})$ as well.

\subsection{Two choices for the same position}\label{sub:3.2}

We first locate the possible successors of $\alpha$ along the sampled cycle.

Take the shorter segment to be $(v_{-L},\ldots,v_{-1})$. As above, $P$ is the conditional law of
$v_0$ given this segment. Equivalently, we may sample the whole ordered cycle and then
draw $\alpha$ from $P$ using only the shorter segment. In particular, even given the whole cycle,
$\alpha$ has law $P$. Set
\[
 A_j=A(v_{-L},\ldots,v_{j-1})\quad (0\le j\le M+1),
 \qquad H=V\setminus\bigcup_{i=-L}^{-1}N(v_i).
\]
Thus $A_1=N(v_0)\cap H$, whereas the set after $\alpha$ is $Y=N(\alpha)\cap H$. Write
\[
 B_0=\varnothing,\qquad B_j=\bigcup_{i=1}^j A_i,\qquad
 R_j=\mu(Y\setminus B_j)\quad(0\le j\le M).
\]
The sets $A_1,\ldots,A_M$ sort vertices in $H$ according to their first neighbor among
$v_0,\ldots,v_{M-1}$. In particular, for $0\le j\le M$,
\[
 A_{j+1}=N(v_j)\cap(H\setminus B_j).
\]

Our goal is to show that $R_1=\mu(Y\setminus A_1)$ is small in expectation. We first show this
for $R_M$.

For $1\le j\le M$ let $\mathcal F_j$ be the information in $\alpha$ and $v_{-L},\ldots,v_{j-1}$. In particular
$A_j,B_j,Y$ are known at this time. The conditional law of $v_j$ given $\mathcal F_j$ is its law given the
segment from $v_{-L}$ through $v_{j-1}$, by the conditional independence used to draw $\alpha$. For
any function $f_j$ on $V$ determined by $\mathcal F_j$ with $|f_j|\le K$ we therefore have
\[
 \E\left|\E[f_j(v_j)\mid\mathcal F_j]-\int_{A_j} f_j\dd\mu\right|\le Kb_{L+j}.
\]
To see this, subtract the two weighted sums term by term and rotate the starting point
to $v_{-L}$. For fixed $K$, summing over $j$ and using~\eqref{eq:4} gives
\begin{equation}\label{eq:5}
 \E\sum_{j=1}^M f_j(v_j)=\E\sum_{j=1}^M\int_{A_j} f_j\dd\mu+O(\varepsilon).
\end{equation}
A term may be omitted by setting $f_j=0$ provided this decision is determined by
$\mathcal F_j$, before $v_j$ is drawn. The total error in~\eqref{eq:5} is at most $K\sum_{j=1}^M b_{L+j}$. We also have
$\E|\mu(A_j)-1|\le b_{L+j}$ for $0\le j\le M+1$.

The longer segment $(v_M,\ldots,v_{k-1})$ contains the shorter one. Let $A'_0$ be its candidate
set and $P'$ the conditional law of $v_0$ given this longer segment. Since $A'_0\subseteq A_0$,
\[
 \E\mu(A_0\setminus A'_0)\le\E|\mu(A_0)-1|+\E|\mu(A'_0)-1|\le b_L+b_{k-M}.
\]
Inserting the two restrictions of $\mu$ between $P$ and $P'$ gives
\begin{equation}\label{eq:6}
 \E\|P-P'\|_1\le b_L+\E\mu(A_0\setminus A'_0)+b_{k-M}\le2(b_L+b_{k-M})=O(\varepsilon).
\end{equation}
In particular $\PP(\alpha\notin A'_0)\le\E\|P-P'\|_1=O(\varepsilon)$, since $P'$ is supported on $A'_0$.

For $W\subseteq V$ set $d_W(y)=\mu(N(y)\cap W)$. To estimate the edges from $y\in Y\cap A_j$ back to
earlier sets, compare two ways of reaching $y$. After extending the short segment by $\alpha,y$,
the candidate mass for the next step is $d_{H\setminus Y}(y)$. After extending it by $v_0,\ldots,v_{j-1},y$,
this mass is $d_{H\setminus B_j}(y)$. These are local tests, even when the path cannot be completed.
For $1\le j\le M$ write
\[
 e(y)=|d_{H\setminus Y}(y)-1|+|d_{H\setminus B_j}(y)-1|\qquad(y\in Y\cap A_j).
\]

The next lemma shows that almost all of $Y$ occurs among the first $M$ sets, and that
choosing a point of $Y$ in either way typically leaves mass close to one for its successor.

\begin{lem}\label{res:3.3}
We have
\[
 \E|\mu(Y)-1|=O(\varepsilon),\qquad
 \E\int_{Y\cap B_M}e(y)\dd\mu(y)=O(\varepsilon),\qquad
 \E R_M=O(\varepsilon).
\]
\end{lem}

\begin{proof}
Conditionally on the shorter segment, $H$ is fixed and $\alpha,v_0$ have the same law.
Hence $(H,Y)$ and $(H,A_1)$ have the same distribution, giving the first assertion by~\eqref{eq:4}.
For the second, apply~\eqref{eq:5} to the functions $f_j(y)=|d_{H\setminus B_j}(y)-1|$. They are bounded by
$5$, and $f_j(v_j)=|\mu(A_{j+1})-1|$. Hence
\[
 \E\sum_{j=1}^M\int_{A_j}f_j(y)\dd\mu(y)\le
 \sum_{j=1}^M b_{L+j+1}+O(\varepsilon)=O(\varepsilon).
\]
Since $B_1=A_1$, the integral of $|d_{H\setminus Y}(y)-1|$ over $Y$ has the same distribution as the
$j=1$ integral on the left. Its restriction to $Y\cap B_M$ is bounded by the full integral. For
the other term in $e(y)$ restrict each integral to $Y\cap A_j$. These intersections are disjoint,
proving the second assertion.

To bound $R_M$ set $H'=V\setminus\bigcup_{i=M}^{k-1}N(v_i)$. Given the longer segment, $\alpha$ and $v_0$ have
laws $P$ and $P'$. Since $d_{H'}\le5$, \eqref{eq:6} gives
\[
 |\E d_{H'}(\alpha)-\E d_{H'}(v_0)|\le5\E\|P-P'\|_1=O(\varepsilon).
\]
The set $N(v_0)\cap H'$ is the next set after extending the longer segment by $v_0$. Its expected
mass differs from one by at most $b_{k-M+1}$. As $H'\subseteq H$, we obtain
\[
 \E\mu(Y\setminus H')=\E\mu(Y)-\E d_{H'}(\alpha)=O(\varepsilon).
\]
A point of $(Y\setminus B_M)\cap H'$ has no neighbor among $v_0,\ldots,v_{M-1}$ or among $v_M,\ldots,v_{k-1}$.
Thus
\[
 R_M\le\mu(Y\setminus H')+\mu(Y\cap E_0).
\]

The bound $\E\mu(E_0)\le2$ alone does not control the last term. Since $E_0\subseteq H$, we have
$\mu(Y\cap E_0)=d_{E_0}(\alpha)$. Condition on the entire ordered cycle. Replacing the law $P$ of
$\alpha$ by $\mu\vert_{A_0}$ costs at most $5b_L$ in expectation. Counting the same edges from their other
endpoints gives
\[
 \E\mu(Y\cap E_0)=\E\int_{A_0}d_{E_0}(z)\dd\mu(z)+O(\varepsilon)
 =\E\int_{E_0}\mu(N(y)\cap A_0)\dd\mu(y)+O(\varepsilon).
\]
Now fix the cycle and its direction, and average the last integral over the $k$ rotations.
The set $E_0$ is fixed. For any $z$, membership in $A_0$ requires that $v_{-1}$ be a neighbor of $z$
preceded by $L-1$ nonneighbors. Such occurrences are separated by at least $L$ steps in
cyclic order. Thus $\PP_{\mathrm{rot}}(z\in A_0)\le1/L$ and
\[
 \E_{\mathrm{rot}}\mu(N(y)\cap A_0)\le d(y)/L.
\]
The remaining expectation is at most $5\E\mu(E_0)/L\le10/L$ by Lemma~\ref{res:3.2}. Combining
the estimates gives
\[
 \E R_M\le b_{L+1}+b_{k-M+1}+10(b_L+b_{k-M})+5b_L+10/L=O(\varepsilon)
\]
by~\eqref{eq:4}.
\end{proof}

\subsection{Counting pairs in \texorpdfstring{$Y$}{Y}}\label{sub:3.3}

Lemma~\ref{res:3.3} locates almost all the mass of $Y$ in $A_1,\ldots,A_M$.
We show that almost all of it lies in $A_1$ alone.

Set $Y_j=Y\cap A_j$ and $w_j=\mu(Y_j)=R_{j-1}-R_j$ for $1\le j\le M$.
For each $y\in Y_j$, the first neighbor of $y$ along $v_0,\ldots,v_{M-1}$
is $v_{j-1}$. For $j\ge 2$ we distinguish whether this neighbor belongs to $Y$.

\newpage
We bound both contributions in terms of the weights of ordered pairs in $Y$.
Neither bound includes pairs whose two entries lie in the same $Y_j$ for
$j\ge 2$. The resulting deficit is $\sum_{j=2}^M w_j^2$.

\begin{lem}\label{res:3.4}
We have $\E\mu(Y\ds A_1)=O(\sqrt{\varepsilon})$.
\end{lem}

\begin{proof}
Write
\[
 W_{\mathrm{in}}=\sum_{i=1}^{M-1}\one_{\{v_i\in Y\}}w_{i+1},
 \qquad
 W_{\mathrm{out}}=\sum_{i=1}^{M-1}\one_{\{v_i\notin Y\}}w_{i+1}.
\]
Thus $W_{\mathrm{in}}+W_{\mathrm{out}}=R_1-R_M$. For the first count,
$w_{i+1}\le R_i$, and $R_i$ is known before choosing $v_i$.
Applying~\eqref{eq:5} to $R_i\one_Y$ gives
\begin{equation}\label{eq:7}
 \E W_{\mathrm{in}}\le \E\sum_{i=1}^{M-1}\one_{\{v_i\in Y\}}R_i
 =\E\sum_{i=1}^{M-1}w_iR_i+O(\varepsilon).
\end{equation}

For the second count we keep the adjacency information, since the mass
outside $Y$ may be large. By the definition of $A_{i+1}$,
$w_{i+1}=d_{Y\setminus B_i}(v_i)$. The function
$z\mapsto\one_{\{z\notin Y\}}d_{Y\setminus B_i}(z)$ is known before
choosing $v_i$ and is bounded by $5$. Hence~\eqref{eq:5} gives
\[
 \E W_{\mathrm{out}}=\E\sum_{i=1}^{M-1}\int_{A_i\setminus Y}
 d_{Y\setminus B_i}(z)\dd\mu(z)+O(\varepsilon).
\]
The later sets $Y_j$ may depend on $v_i$, so we group terms by $Y_j$ only
after applying~\eqref{eq:5}. For each realized path, $y\in Y_j$ belongs
to $Y\setminus B_i$ exactly when $i<j$. Reversing the order of summation gives
\[
\begin{aligned}
 \sum_{i=1}^{M-1}\int_{A_i\setminus Y}d_{Y\setminus B_i}(z)\dd\mu(z)
 &=\sum_{j=2}^M\int_{Y_j} d_{B_{j-1}\setminus Y}(y)\dd\mu(y)\\
 &\quad+\int_{Y\setminus B_M} d_{B_{M-1}\setminus Y}(y)\dd\mu(y).
\end{aligned}
\]
The last integral is at most $5R_M$, since the $A_i$ are disjoint and
$d(y)<5$. Hence
\[
 \E W_{\mathrm{out}}\le\E\sum_{j=2}^M\int_{Y_j}
 d_{B_{j-1}\setminus Y}(y)\dd\mu(y)+5\E R_M+O(\varepsilon).
\]

For $y\in Y_j$, comparing the two possible continuations after $y$ gives
\[
\begin{aligned}
 d_{B_{j-1}\setminus Y}(y)&\le d_{B_j\setminus Y}(y)\\
 &=d_{H\setminus Y}(y)-d_{H\setminus B_j}(y)+d_{Y\setminus B_j}(y)\\
 &\le e(y)+R_j.
\end{aligned}
\]
Indeed, the two degrees in the difference count the same neighbors in
$H\setminus(B_j\cup Y)$. Their difference measures the gain on $B_j\setminus Y$
less the loss on $Y\setminus B_j$. Integrating and using Lemma~\ref{res:3.3},
we obtain
\begin{equation}\label{eq:8}
 \E W_{\mathrm{out}}\le \E\sum_{j=2}^M w_jR_j+O(\varepsilon).
\end{equation}

To add the two estimates, set $K=\sum_{j=2}^M w_jR_j$ and
$\Delta=\sum_{j=2}^M w_j^2$. The product $w_jR_j$ counts pairs with first
point in $Y_j$ and second point still uncovered at step $j$. These pairs
and their reversals account for all ordered pairs in $Y\setminus A_1$
except those lying in the same $Y_j$ or both outside $B_M$. Counting also
pairs with coincident entries in the same block or in the tail, we get
\[
 2K+\Delta=\sum_{j=2}^M(2w_jR_j+w_j^2)
 =\sum_{j=2}^M(R_{j-1}^2-R_j^2)=R_1^2-R_M^2.
\]

The sum in~\eqref{eq:7} is $w_1R_1+K-w_MR_M$. Dropping its last nonpositive
term and adding \eqref{eq:8} gives
\[
\begin{aligned}
 \E(R_1-R_M)&\le\E(w_1R_1+2K)+O(\varepsilon)\\
 &=\E(R_0R_1-R_M^2-\Delta)+O(\varepsilon),
\end{aligned}
\]
since $w_1=R_0-R_1$. As $R_1\le5$ and $\E|R_0-1|+\E R_M=O(\varepsilon)$, we have
\[
 0\le \E\Delta\le 5\E|R_0-1|+\E R_M+O(\varepsilon)=O(\varepsilon).
\]

Small $\Delta$ alone does not exclude substantial mass spread over many small
sets. The sum $W_{\mathrm{in}}$, however, uses only indices $i$ with $v_i\in Y$.
Set $J=\sum_{i=1}^{M-1}\one_{\{v_i\in Y\}}$. By~\eqref{eq:5} applied to $\one_Y$,
\[
 \E J=\E\sum_{i=1}^{M-1}w_i+O(\varepsilon)\le \E R_0+O(\varepsilon)
 =1+O(\varepsilon).
\]
The corresponding $w_{i+1}^2$ are distinct terms of $\Delta$.
Applying Cauchy--Schwarz first to the sum and then to its expectation gives
\[
 \E W_{\mathrm{in}}\le\E\sqrt{J\Delta}\le\sqrt{\E J\,\E\Delta}
 =O(\sqrt{\varepsilon}).
\]
Only the second count remains, so $K$ now occurs just once. Since
$2K\le R_1^2$ and $R_1^2\le R_0R_1\le R_1+5|R_0-1|$,
\[
 \E R_1=\E W_{\mathrm{out}}+O(\sqrt{\varepsilon})
 \le\tfrac12\E R_1^2+O(\sqrt{\varepsilon})
 \le\tfrac12\E R_1+O(\sqrt{\varepsilon}).
\]
It follows that $\E R_1=O(\sqrt{\varepsilon})$. Finally $Y$ and $A_1$
have the same distribution, so $\E\mu(Y\ds A_1)=2\E\mu(Y\setminus A_1)
=2\E R_1=O(\sqrt{\varepsilon})$.
\end{proof}

We can now check the remaining adjacencies of $\alpha$.

\begin{proof}[Proof of Proposition~\ref{res:3.1}]
By~\eqref{eq:6}, $\alpha$ has the required adjacencies to $v_M,\ldots,v_{k-1}$
with probability $1-O(\varepsilon)$. For $1\le j<M$, no position from $-L$
to $-1$ is consecutive to $j$, since $L+M+1\le k-2$. The cycle is induced,
so $v_j\in H$. Thus $v_j$ has different adjacencies to $\alpha$ and $v_0$
precisely when $v_j\in Y\ds A_1$. The set $Y\ds A_1$ is known before
choosing $v_1$. By~\eqref{eq:5}, disjointness of the $A_j$ and Lemma~\ref{res:3.4},
\[
\begin{aligned}
 \E\sum_{j=1}^{M-1}\one_{\{v_j\in Y\ds A_1\}}
 &=\E\sum_{j=1}^{M-1}\mu(A_j\cap(Y\ds A_1))+O(\varepsilon)\\
 &\le \E\mu(Y\ds A_1)+O(\varepsilon)=O(\sqrt{\varepsilon}).
\end{aligned}
\]
Together the two tests cover every position except $0$. There is no
restriction on the adjacency of $\alpha$ to $v_0$. By the trace characterization,
$\PP(\alpha\notin S_0)=O(\sqrt{\varepsilon})$. Given the cycle, $\alpha$ has
law $P$, and $S_0\subseteq A_0$. The comparison at the start of this section now gives
\[
 \E|s_0-1|\le b_L+\E(1-P(S_0))=b_L+\PP(\alpha\notin S_0)=O(\sqrt{\varepsilon}).
\]
Since $\sqrt{\varepsilon}=k^{-1/12}$, this proves the first assertion.
Disjointness and rotation give $\E\mu(U)=k-\sum_i\E s_i=k(1-\E s_0)=O(k^{11/12})$.
\end{proof}

\section{Replacing a prescribed vertex}\label{sec:4}

To compare neighborhoods in Section~\ref{sec:5} we must control each prescribed vertex $x$, however small its weight. We first relate wrong adjacencies to failures of assignment and then count cycles through $x$ by choosing $x$ last.

If $x\in S_i$, set $I(x)=i$ and $S(x)=S_i$. If $x\in U$, set $S(x)=\varnothing$ and leave $I(x)$ undefined. Two vertices assigned to distinct positions form a \emph{wrong pair} if they are adjacent and the positions are nonconsecutive, or nonadjacent and the positions are consecutive. For assigned $x$ let $r(x)$ be the mass of its wrong partners plus $\mu(N(x)\cap U)$. Set $r(x)=0$ for $x\in U$.

We will need the mass of $S(x)$ under both the original law and the law conditional on the cycle containing $x$.

\begin{prop}\label{res:4.1}
Uniformly over $x\in V$ we have
\[
 \E_\sigma|\mu(S(x))-1|+\E_{\sigma_x}|\mu(S(x))-1|+\E_\sigma r(x)=O(k^{-1/48}).
\]
\end{prop}

\subsection{Wrong pairs}\label{sub:4.1}

We will use the average estimate from Section~\ref{sec:3} to find a reference cycle on which both the unassigned mass and the total weight of wrong pairs are small.

Write $\beta_x=\PP(x\in U)$. By Proposition~\ref{res:3.1}, $\sum_x a_x\beta_x=\E\mu(U)=O(k^{11/12})$. Replacing a vertex by a wrong partner of $x$ makes the trace of $x$ illegal. We bound the weight of such pairs by counting the reverse replacements.

\begin{lem}\label{res:4.2}
For every $x$,
\[
 \E r(x)\le 120\beta_x+\sum_{y\in N(x)}a_y\beta_y.
\]
In particular, $\E\sum_x a_xr(x)=O(k^{11/12})$.
\end{lem}

\begin{proof}
For each $j$ separately, start from $\vv$ and resample only $v_j$ from its conditional law on $S_j$. Write $\vv^{(j)}$ for the resulting cycle. Given $\vv$, the probability of choosing $y\in S_j$, multiplied by $s_j$, is $a_y$. If $x$ is assigned and $y\in S_j$ is a wrong partner of $x$, then $j\ne I(x)$. Replacing $v_j$ by $y$ changes the trace of $x$ precisely at $j$. The new trace is illegal for $I(x)$, since $j$ is a prescribed entry there. It cannot be legal for any other position, since legal traces for distinct positions differ in at least two entries.

Let $U^{(j)}$ be the unassigned set for $\vv^{(j)}$. Since resampling leaves $s_j$ unchanged, exchangeability gives
\[
 \E\big[s_j\one_{\{x\notin U,\ x\in U^{(j)}\}}\big]
 =\E\big[s_j\one_{\{x\in U,\ x\notin U^{(j)}\}}\big].
\]
\newpage
\noindent Summing the left sides over $j$ counts at least the expected mass of the wrong partners of $x$, each of which lies in exactly one $S_j$.

For the right sides, fix the original cycle with $x\in U$. A trace that can become legal by a single change has at most four entries and retains at least one of them. Each retained entry lies in a legal trace for at most three positions, each with two possible traces. Thus there are at most $4\cdot3\cdot2$ choices for the resulting trace, each determining the changed position. Since $s_j<5$, the sum of the right sides is at most $120\beta_x$.

The remaining contribution to $\E r(x)$ is at most $\E\mu(N(x)\cap U)=\sum_{y\in N(x)}a_y\beta_y$. Multiplying by $a_x$ and summing over $x$, this last term contributes $\sum_y a_y\beta_y d(y)\le 5\sum_y a_y\beta_y=O(k^{11/12})$, as required.
\end{proof}

\subsection{Choosing the first edge}\label{sub:4.2}

Fix $x\in V$. We need a rule that selects a unique directed starting edge for almost every cycle under both $\sigma$ and $\sigma_x$. The rule will use two sets determined by a single reference cycle.

\begin{lem}\label{res:4.3}
There are disjoint sets $T_0,T_1\subseteq V\setminus\{x\}$ with the following property. Let $E$ be the event that the cycle meets each set in exactly one vertex and that these two vertices are consecutive. Then $\sigma(E^c)+\sigma_x(E^c)=O(k^{-1/24})$.
\end{lem}

\begin{proof}
By Proposition~\ref{res:3.1} and Lemma~\ref{res:4.2}, choose a reference cycle on which $\mu(U)+\sum_y a_yr(y)$ is at most its expectation, which is $O(k^{11/12})$. Set $B_i=S_i\setminus\{x\}$ for this cycle. Call the vertices in $D=V\setminus\bigcup_i B_i$ uncovered. Then $\mu(D)=O(k^{11/12})$ since $a_x\le 1$.

Count as errors the wrong pairs between distinct $B_i$ and the edges from $\bigcup_i B_i$ to $D$. With each pair $yz$ weighted by $a_ya_z$, the total weight of errors is at most $\sum_y a_yr(y)+a_x d(x)=O(k^{11/12})$. Indeed, only edges incident with $x$ can become new errors when we remove $x$ from the sets.

Fix $\nu\in\{\sigma,\sigma_x\}$ and draw a fresh cycle $C$ from $\nu$. For $S\subseteq V\setminus\{x\}$ with $1\le |S|\le 2$, \eqref{eq:2} gives
\[
 \PP_{\sigma_x}(S\subseteq C)
 =\frac{\PP_\sigma(S\cup\{x\}\subseteq C)}{a_x}
 \le e^{|S|+1}\prod_{y\in S}a_y.
\]
The same upper bound holds under $\sigma$. Thus $\E_\nu|C\cap D|=O(k^{11/12})$ and the expected number of errors in $C$ is $O(k^{11/12})$. Indeed, $x$ itself accounts for at most one uncovered vertex and at most two errors, since errors involving $x$ are edges of the induced cycle.

Write $Z_i=|C\cap B_i|$. Counting ordered pairs in each $B_i$ gives
\[
 \E_\nu\sum_i Z_i^2=\E_\nu\sum_i(Z_i+Z_i(Z_i-1))
 \le k+e^3\sum_i\mu(B_i)^2\le (1+5e^3)k.
\]
Mark each $B_i$ incident with an error in $C$. If $C$ lies entirely in one $B_i$, mark that set as well. Since each error marks at most two sets, the collection $\mathcal M$ of marked indices satisfies $\E_\nu|\mathcal M|=O(k^{11/12})$. Thus
\[
 \E_\nu\sum_{i\in\mathcal M} Z_i
 \le\E_\nu\sqrt{|\mathcal M|\sum_i Z_i^2}
 \le\sqrt{\E_\nu|\mathcal M|\cdot\E_\nu\sum_i Z_i^2}=O(k^{23/24}).
\]

\newpage
For an unmarked $B_i$, every vertex of $C$ in another set has the same adjacency to all of $C\cap B_i$, and no vertex of $C\cap D$ has a neighbor in $C\cap B_i$. Thus $C\cap B_i$ is a proper module of the induced cycle, so $Z_i\le 1$. Let $\mathcal G$ consist of the unmarked indices $i$ with $Z_i=1$. Then
\[
 k-|\mathcal G|=|C\cap D|+\sum_{i\in\mathcal M}Z_i.
\]
If $i,i+1\in\mathcal G$, their two vertices are adjacent, hence consecutive on the induced cycle. Thus if $E_i$ denotes the event in the lemma for $B_i,B_{i+1}$, at most $2(k-|\mathcal G|)$ events $E_i$ fail on any cycle.

Taking expectations for each choice of $\nu$ gives
\[
 \sum_i\big(\sigma(E_i^c)+\sigma_x(E_i^c)\big)=O(k^{23/24}).
\]
Choose an index minimizing the summand and set $T_0=B_i$, $T_1=B_{i+1}$. The chosen summand is $O(k^{-1/24})$ uniformly in $x$. These sets may depend on $x$ but are fixed before the cycle to be counted is sampled.
\end{proof}

\subsection{Leaving \texorpdfstring{$x$}{x} to the last step}\label{sub:4.3}

We compare the distribution of $S(x)$ when $x$ is assigned with its distribution on cycles through $x$. For every bounded function $f$ of a vertex set,
\begin{equation}\label{eq:9}
 \E_\sigma\big[\one_{\{x\notin U\}}f(S(x))\big]
 =\E_{\sigma_x}\big[\mu(S(x))f(S(x))\big].
\end{equation}
Indeed, fix all positions except $i$. The set $S_i$ is then fixed. The conditional probability of choosing $x$ at $i$ is $a_x\one_{\{x\in S_i\}}/s_i$, so
\[
 \E_\sigma\big[\one_{\{v_i=x\}}s_if(S_i)\big]
 =a_x\E_\sigma\big[\one_{\{x\in S_i\}}f(S_i)\big].
\]
Sum over $i$, using disjointness of the $S_i$, and divide by $\PP_\sigma(x\in C)=a_x$. This proves~\eqref{eq:9}. In particular
\begin{equation}\label{eq:10}
 \E_{\sigma_x}\mu(S(x))=\PP_\sigma(x\notin U)\le 1.
\end{equation}
It therefore suffices to control the expected shortfall $\E_{\sigma_x}(1-\mu(S(x)))_+$, where $u_+=\max\{u,0\}$.

\begin{proof}[Proof of Proposition~\ref{res:4.1}]
Fix the sets $T_0,T_1$ from Lemma~\ref{res:4.3}, and let $E$ be the event in that lemma. Every unordered cycle in $E$ has a unique ordering with $v_0\in T_0$ and $v_1\in T_1$. Starting from this edge we reveal a contiguous path, extending it at either end. Take all of $T_0$ and $T_1$ as the first two candidate sets. Stop if the chosen pair cannot be completed to a cycle in $E$. At each subsequent step, the candidates are the unused vertices that can occupy the specified next position in some cycle in $E$ extending the path in its given order.

\newpage
Initially extend the path at $v_1$. While at least two positions remain unfilled, switch ends the first time the current end $v_j$ is adjacent to $x$. In this case leave position $j+1$ unfilled, choose $v_{k-1},v_{k-2},\ldots,v_{j+2}$ in that order and finish with $v_{j+1}$ (Figure~\ref{fig:3}). We form the candidate set for position $j+1$ only at the last step. If no switch occurs, continue in the original direction. In either case the last vertex must be adjacent to both ends and complete a cycle in $E$.

Since $x\notin T_0\cup T_1$, it cannot be one of the first two vertices. Before a switch, a nonclosing step extends an end not adjacent to $x$. After a switch, choosing $x$ before the last step would make $v_jx$ a chord. Thus every cycle in $E$ containing $x$ uses $x$ last.

\begin{figure}[!ht]
\centering
\begin{minipage}[c]{.46\linewidth}
\centering\hspace*{.14bp}%
\begin{tikzpicture}[x=1.7cm,y=1.48cm,font=\small,
  point/.style={circle,draw,minimum size=5.5mm,inner sep=0pt,line width=.68pt},
  cyclestep/.style={-{Stealth[length=2.1mm,width=1.6mm]},line width=.75pt},
  every label/.style={inner sep=2.14pt}]
  \foreach \i/\a/\t in {1/0/v_0,2/1/v_1,3/2/v_2,4/3/u}
    \node[point,label=above:{$\t$}] (p\i) at (\a,0) {$\i$};
  \foreach \i/\a in {5/0,6/1,7/2}
    \node[point] (p\i) at (\a,-1) {$\i$};
  \node[point,label=right:{$x$}] (p8) at (3,-1) {$8$};
  \foreach \a/\b in {1/2,2/3,3/4,5/6,6/7}
    \draw[cyclestep] (p\a) -- (p\b);
  \draw[cyclestep] (p1) to[out=205,in=155] (p5);
  \draw[cyclestep,dashed] (p7) -- (p8);
  \draw[line width=1pt] (p4) -- (p8);
\end{tikzpicture}
\end{minipage}\hfill
\begin{minipage}[c]{.515\linewidth}
\small\raggedright\refstepcounter{figure}\label{fig:3}%
\textbf{Figure~\thefigure. Choosing $x$ last.} Numbers give the order of selection. Arrows show how the path grows. On reaching $u$ at step $4$, we continue from $v_0$. Choosing $x$ at step $5$, $6$ or $7$ would make $ux$ a chord.
\end{minipage}
\end{figure}

Along each successful sequence the candidate sets, including the last one, are disjoint. The event $E$ excludes vertices of $T_0\cup T_1$ after the first two steps. At each subsequent nonclosing step all candidates are neighbors of the end being extended. The choice fixes both cycle neighbors of that end. Any other candidate from this step would give a chord if used later, and so is excluded from all later candidate sets, even those formed after switching ends.

Let $\mathcal P$ consist of the sequences of the first $k-1$ choices that admit a completion. For $p\in\mathcal P$ write $b(p)$ for the product of the weights chosen, $q_1,\ldots,q_{k-1}$ for their successive candidate masses, and $q(p)$ for the mass of all possible last vertices. The revealed path and the fixed vertex $x$ determine the next end, even for cycles avoiding $x$. Thus a cycle in $E$ gives exactly one successful sequence, and that sequence determines the cycle. Grouping by the first $k-1$ choices gives
\begin{equation}\label{eq:11}
 \sum_{p\in\mathcal P}b(p)q(p)=F\sigma(E)\ge 1-O(k^{-1/24}).
\end{equation}

We now bound the weight of paths with too few completions. Set $t(p)=1/\prod_{i=1}^{k-1}q_i$. If we choose proportionally to weight among the candidates at each step, the probability of reaching $p$ is $b(p)t(p)$. These events are disjoint, and the first pair might not admit any completion. Hence
\[
 \sum_{p\in\mathcal P}b(p)t(p)\le 1.
\]
As in Lemma~\ref{res:3.2}, we apply the arithmetic-geometric mean inequality to square roots. The $k$ numbers $q_1,\ldots,q_{k-1},t(p)$ have product one, and disjointness gives $\sum_{i<k}q_i\le k-q(p)$. Using $2\sqrt u\le 1+u$, we obtain
\[
 2k\le 2\sqrt{t(p)}+2\sum_{i<k}\sqrt{q_i}
 \le 2\sqrt{t(p)}+(k-1)+k-q(p).
\]
Thus $2\sqrt{t(p)}\ge 1+q(p)$, or equivalently
\[
 t(p)\ge\frac{(1+q(p))^2}{4}=q(p)+\frac{(1-q(p))^2}{4}.
\]
Multiply by $b(p)$, sum and use~\eqref{eq:11} to get
\begin{equation}\label{eq:12}
 \sum_{p\in\mathcal P} b(p)(1-q(p))^2
 \le 4(1-F\sigma(E))\le 4(1-\sigma(E))=O(k^{-1/24}).
\end{equation}

Let $\mathcal P_x$ consist of the sequences in $\mathcal P$ that can be completed by $x$. They are in bijection with the unordered cycles in $E$ containing $x$. Under $\sigma_x$ the probability of such a cycle is $a_xb(p)/(Fa_x)=b(p)/F$. Thus the factor $a_x$ cancels before we estimate any error.

For $p\in\mathcal P_x$, consider the cycle obtained by completing $p$ with $x$. Every possible last vertex replaces $x$ in the same position. Conversely, a replacement preserves $E$ precisely when it avoids $T_0\cup T_1$, since the initial two vertices are fixed. It then gives the same first $k-1$ choices, as the rule uses only the revealed path and the prescribed vertex $x$. Hence
\[
 q(p)=\mu\big(S(x)\setminus(T_0\cup T_1)\big)\le\mu(S(x)).
\]
Set $\eta_x=\sigma(E^c)+\sigma_x(E^c)=O(k^{-1/24})$. By~\eqref{eq:12} and $F\ge 1$,
\[
 \begin{aligned}
 \E_{\sigma_x}(1-\mu(S(x)))_+^2
 &\le \sigma_x(E^c)+\frac{1}{F}\sum_{p\in\mathcal P_x}b(p)(1-q(p))^2\\
 &\le \sigma_x(E^c)+4\sigma(E^c)\le 4\eta_x.
 \end{aligned}
\]
Cauchy--Schwarz gives $\E_{\sigma_x}(1-\mu(S(x)))_+\le 2\sqrt{\eta_x}$. By~\eqref{eq:10}, the expected excess above one is at most the expected shortfall. Consequently
\[
 \E_{\sigma_x}|\mu(S(x))-1|\le 4\sqrt{\eta_x},\qquad
 \beta_x=1-\E_{\sigma_x}\mu(S(x))\le 2\sqrt{\eta_x}.
\]
Both bounds are $O(k^{-1/48})$ uniformly in $x$. Restoring the term $\beta_x f(\varnothing)$ in~\eqref{eq:9} gives, for $|f|\le 1$,
\begin{equation}\label{eq:13}
 \big|\E_\sigma f(S(x))-\E_{\sigma_x}f(S(x))\big|
 \le \beta_x+\E_{\sigma_x}|\mu(S(x))-1|=O(k^{-1/48}).
\end{equation}
Use $f(B)=|\mu(B)-1|/5$ on sets of mass at most $5$, and zero elsewhere, to obtain $\E_\sigma|\mu(S(x))-1|=O(k^{-1/48})$. Lastly, Lemma~\ref{res:4.2} gives $\E r(x)\le 120\beta_x+d(x)\max_y\beta_y=O(k^{-1/48})$.
\end{proof}

\section{The partition of the graph}\label{sec:5}

In this section we only need the errors in Proposition~\ref{res:4.1} to be $o(1)$ uniformly in the vertex. We first recognize when two vertices belong to the same part, then identify the two neighboring parts of each part. Finally we use maximality to rule out even a single incorrect pair between parts.

\subsection{Recognizing vertices in the same part}\label{sub:5.1}

Two vertices in one part of a substitution may disagree on adjacencies within that part. Two vertices in different parts disagree on at least two other parts. We exploit the gap between these two numbers.

\newpage
We now make this comparison without assuming that any one cycle works for all vertices.

\begin{lem}\label{res:5.1}
For all sufficiently large $k$ the relation
\[
 x\sim y \quad\Longleftrightarrow\quad \mu(N(x)\ds N(y))<3/2
\]
is an equivalence relation. Writing $B(x)$ for the class of $x$, we have uniformly in $x$,
\[
 \mu(B(x))=1+o(1), \qquad \E\mu(S(x)\ds B(x))=o(1).
\]
\end{lem}

\begin{proof}
Fix $x$. Proposition~\ref{res:4.1} controls the mass of $S(x)$. To estimate the masses of the two neighboring sets as well, sum over all possible neighbors of $x$ on the cycle. Conditioning on each such vertex $y$ and using Proposition~\ref{res:4.1} under $\sigma_y$ gives
\[
 \E\sum_{i:v_i\in N(x)} |s_i-1|
 =\sum_{y\in N(x)}a_y\,\E_{\sigma_y}|\mu(S(y))-1|=o(1),
\]
since $d(x)<5$. If $x$ is assigned, the two positions next to $I(x)$ occur in this sum.

Now fix $x,y$. By Proposition~\ref{res:4.1} both are assigned with probability $1-o(1)$. By the preceding estimate and Markov's inequality, with probability $1-o(1)$ their own and neighboring sets all have mass $1+o(1)$ and $r(x)+r(y)=o(1)$. Here and below, a nonnegative error with expectation at most $\delta_k=o(1)$, where $\delta_k>0$, exceeds $\sqrt{\delta_k}$ with probability at most $\sqrt{\delta_k}$.

Work on this event and set $i=I(x)$, $j=I(y)$. If $i=j$, each disagreement outside $S_i$ contributes to $r(x)$ or $r(y)$. Thus
\[
 \mu(N(x)\ds N(y))\le s_i+r(x)+r(y)=1+o(1).
\]
If $i\ne j$, choose two positions $a,b$ outside $\{i,j\}$ that are each consecutive to exactly one of $i,j$. Such positions exist by the argument for two-element modules in Section~\ref{sec:2}. Every vertex of $S_a\cup S_b$ distinguishes $x$ and $y$ unless it is a wrong partner of at least one of them. Hence
\[
 \mu(N(x)\ds N(y))\ge s_a+s_b-r(x)-r(y)=2-o(1).
\]
The two bounds lie on opposite sides of $3/2$ for large $k$. Thus with probability $1-o(1)$,
\begin{equation}\label{eq:14}
 x\sim y \quad\Longleftrightarrow\quad I(x)=I(y).
\end{equation}
For any three specified vertices the probability that a vertex is unassigned or a comparison fails is $o(1)$, uniformly in the triple. Thus there is a cycle on which all three comparisons hold. On this cycle equality of positions is transitive, and the relation $\sim$ is independent of the cycle. This proves transitivity. The cycle may depend on the triple. Reflexivity and symmetry are immediate.

To estimate the mass of the class, set $p_y=\PP(y\in S(x))$. For $y\in B(x)$ we have $p_y=1-o(1)$ uniformly by \eqref{eq:14}. Hence
\[
 (1-o(1))\mu(B(x))\le\sum_{y\in B(x)}a_yp_y\le\E\mu(S(x))=1+o(1).
\]
In particular $\mu(B(x))$ is bounded, so $\E\mu(B(x)\setminus S(x))=\sum_{y\in B(x)}a_y(1-p_y)=o(1)$.

For $y\notin B(x)$, \eqref{eq:14} gives $p_y=o(1)$ uniformly. Summing this alone over a set of mass as large as $k$ need not give $o(1)$. However, for $y$ to belong to $S(x)$, the cycle must contain two distinct common neighbors of $x,y$, one on either side of their position. Counting the possible pairs by \eqref{eq:2} gives
\[
 p_y\le \sum_{\substack{u,v\in N(x)\cap N(y)\\u\ne v}}
 \PP(\{u,v\}\subseteq C)\le e^2\mu(N(x)\cap N(y))^2.
\]
Choose $\delta=\delta(k)=o(1)$ such that $p_y\le\delta$ for every $x$ and $y\notin B(x)$. Taking the geometric mean of the two bounds gives $p_y\le e\sqrt{\delta}\,\mu(N(x)\cap N(y))$ for these $y$. Summing first over the common neighbor gives
\[
 \E\mu(S(x)\setminus B(x))\le e\sqrt{\delta}\sum_y a_y\mu(N(x)\cap N(y))
 =e\sqrt{\delta}\sum_{z\in N(x)}a_zd(z)=o(1).
\]
Here $\sum_{z\in N(x)}a_zd(z)\le 5d(x)<25$. The two estimates yield $\E\mu(S(x)\ds B(x))=o(1)$ and hence $|\mu(B(x))-\E\mu(S(x))|=o(1)$.
\end{proof}

\subsection{The graph on the classes}\label{sub:5.2}

We identify the two neighboring classes of $B(x)$ from $N(x)$. We also locate the representative at the position to which $x$ is assigned. We will need this information to replace two vertices at once.

\begin{lem}\label{res:5.2}
For all sufficiently large $k$ there is a $2$-regular graph $Q$ on the classes such that, uniformly in $x$,
\[
 \mu\left((N(x)\setminus B(x))\ds\bigcup_{B\in N_Q(B(x))}B\right)=o(1).
\]
For prescribed $x,y$ in distinct classes, with probability $1-o(1)$ both are assigned to distinct positions, and those positions are consecutive if and only if their classes are adjacent in $Q$. For each prescribed $x$, with probability $1-o(1)$ it is assigned and $v_{I(x)}\in B(x)$.
\end{lem}

\begin{proof}
Fix $x$. Lemma~\ref{res:5.1} bounds $\E_\sigma\mu(S(y)\ds B(y))$ uniformly by $o(1)$. The function $S\mapsto\mu(S\ds B(y))$ is bounded by $7$ on the possible replacement sets, since $\mu(S)<5$ and $\mu(B(y))=1+o(1)$. Applying \eqref{eq:13} after dividing by $7$ and setting the function to zero elsewhere gives the same estimate under $\sigma_y$. Conditioning on the neighbors of $x$ as in Lemma~\ref{res:5.1} gives
\[
 \E\sum_{i:v_i\in N(x)}\mu(S_i\ds B(v_i))
 =\sum_{y\in N(x)}a_y\,\E_{\sigma_y}\mu(S(y)\ds B(y))=o(1).
\]
Thus with probability $1-o(1)$, $x$ is assigned to a position $i$, $S_i$ differs from $B(x)$ by mass $o(1)$, and $S_{i-1},S_{i+1}$ differ from $B(v_{i-1}),B(v_{i+1})$, respectively, by mass $o(1)$. These three classes are distinct since the three replacement sets are disjoint and each class has mass $1+o(1)$.

\newpage
We may also assume $r(x)=o(1)$. By its definition,
\[
 \mu\bigl((N(x)\setminus S_i)\ds(S_{i-1}\cup S_{i+1})\bigr)=r(x).
\]
Replacing $S_i,S_{i-1},S_{i+1}$ by their respective classes increases this error by at most the sum of the three symmetric differences. Hence $N(x)\setminus B(x)$ differs from $B(v_{i-1})\cup B(v_{i+1})$ by mass $o(1)$. These are exactly the two classes $B\ne B(x)$ for which $\mu(N(x)\cap B)>1/2$. This identifies them independently of the cycle.

For two vertices of the same class, \eqref{eq:14} and the preceding estimates give a cycle on which both comparisons hold and their positions agree. They therefore select the same two classes. To see that the selection is symmetric, suppose $X$ selects $Y$. By uniformity in $x$, the weight of the edges between them is
\[
 \sum_{x\in X}a_x\mu(N(x)\cap Y)=\mu(X)\mu(Y)-o(1)=1+o(1).
\]
If $Y$ did not select $X$, counting from $Y$ would give only $o(1)$. This defines the $2$-regular graph $Q$ and proves the displayed estimate.

Fix $x,y$ in distinct classes. With probability $1-o(1)$ the preceding estimates hold for both vertices and, by \eqref{eq:14}, their positions $i=I(x)$ and $j=I(y)$ are distinct. On this event, if $j=i\pm1$, then $S_j$ differs by mass $o(1)$ from both $B(y)$ and the neighbor class identified on that side of $i$. These two classes must coincide. Conversely, if $B(y)$ is a neighbor class of $B(x)$, then $S_j$ and one of $S_{i-1},S_{i+1}$ both contain all but $o(1)$ of $B(y)$. Since different replacement sets are disjoint, their positions coincide.

Finally, fix $x$ and condition on all positions except a fixed $i$. If $x\in S_i$, the conditional probability of $v_i\notin B(x)$ is $\mu(S_i\setminus B(x))/s_i$. The event $x\in S_i$ and the set $S_i$ are determined by the other positions, and at most one $i$ satisfies $x\in S_i$. Summing gives
\[
 \begin{aligned}
 \PP\bigl(x\notin U,\ v_{I(x)}\notin B(x)\bigr)
 &=\E\sum_i\one_{\{x\in S_i\}}\frac{\mu(S_i\setminus B(x))}{s_i}\\
 &\le \PP\bigl(\mu(S(x))<1/2\bigr)\\
 &\qquad{}+2\E\mu(S(x)\setminus B(x))=o(1).
 \end{aligned}
\]
Together with $\PP(x\in U)=o(1)$, this proves the last assertion.
\end{proof}

\subsection{Edges between the classes}\label{sub:5.3}

We show that correcting a single wrong adjacency increases the total weight of induced $k$-cycles. To count the gain we replace two representatives in a typical cycle. To bound the loss we use the fact that every vertex of an induced cycle has exactly two neighbors on it.

\begin{proof}[Proof of Proposition~\ref{res:2.1}]
Call a pair of vertices in different classes incorrect if its adjacency disagrees with $Q$. By Lemma~\ref{res:5.2}, each vertex has only $o(1)$ mass of incorrect partners. Also, $Q$ has no triangle. Otherwise, fix one vertex in each of the three classes of a triangle. Applying the lemma to the three pairs simultaneously would give three distinct, pairwise consecutive positions on a $k$-cycle, which is impossible for $k\ge 5$.

\newpage
Suppose $xy$ is an incorrect pair, with $x\in X$ and $y\in Y$. Let $G'$ be obtained by changing just this adjacency. Write $L,L'$ for the links of $\{x,y\}$ in $G,G'$, respectively, with the same weights. We compare the two links before checking whether the change preserves triangle-freeness. All upper bounds from Lemma~\ref{res:2.2} will be applied in $G$.

\smallskip
\noindent\emph{The new link.}
By Lemma~\ref{res:5.2}, with probability $1-o(1)$ the vertices $x,y$ are assigned to distinct positions $i,j$ whose adjacency on the cycle agrees with that of $X,Y$ in $Q$, and $u=v_i\in X$, $v=v_j\in Y$. For each unordered cycle admitting such an ordering, fix one such ordering and count the cycle once. These cycles have total weight at least $(1-o(1))F$, since they include every successful sample after we forget the order.

Set $R=C\setminus\{u,v\}$. Neither $x$ nor $y$ belongs to $R$, as a vertex on the cycle can be assigned only to its own position. The replacement conditions prescribe all adjacencies of $x$ and $y$ to $R$. The change to $xy$ gives the remaining required adjacency or nonadjacency. Thus $R\cup\{x,y\}$ induces a $k$-cycle in $G'$.

For fixed $R$, the ordered pair $(u,v)\in X\times Y$ determines the original vertex set $R\cup\{u,v\}$. There is no factor of $2k$, since we chose only one ordering of each original cycle. Bounding the sum over possible pairs by the sum over $X\times Y$ gives
\[
 (1-o(1))F\le
 \sum_{\substack{R\subseteq V\setminus\{x,y\}\\R\cup\{x,y\}\in\C_k(G')}}
 \left(\prod_{z\in R}a_z\right)\mu(X)\mu(Y)=\mu(X)\mu(Y)L'.
\]
Since both classes have mass $1+o(1)$, we have $L'\ge(1-o(1))F$.

\smallskip
\noindent\emph{The old link.}
Write $D(z)$ for the set of incorrect partners of $z$. List $X,Y$ and the two neighbors of $X$ in $Q$, and let $B$ be the union of these at most four classes. In estimating $L$, discard each cycle containing an incorrect pair other than $xy$ with at least one endpoint in $B$.

A second incorrect pair $xz$ contributes at most $a_zL_{\{x,y,z\}}$, and similarly for $yz$. A pair $zw$ disjoint from $\{x,y\}$, with $z\in B$, contributes at most $a_za_wL_{\{x,y,z,w\}}$. A cycle may be counted more than once in these upper bounds. By Lemma~\ref{res:2.2}, the total discarded contribution is at most
\[
 e^3F\bigl(\mu(D(x))+\mu(D(y))\bigr)+e^4F\sum_{z\in B}a_z\mu(D(z))=o(F),
\]
since $\mu(B)=O(1)$ and $\max_z\mu(D(z))=o(1)$.

For each remaining cycle $C$, every listed class meets $C$ in at most one vertex. Indeed, in $G'[C]$ its intersection with $C$ is a module, since all pairs between this class and other classes on $C$ now agree with $Q$. This module is proper since $x,y$ belong to distinct classes. The graph $G'[C]$ is obtained from a $k$-cycle by changing one pair, so it is prime by Section~\ref{sec:2}.

If $xy$ is a missing edge, $Y$ is a neighbor class of $X$ and its only representative $y$ is not adjacent to $x$ in $G[C]$. Only the other neighbor class can supply a neighbor of $x$, and it supplies at most one. This is impossible on a cycle. Hence $L=o(F)$.

\newpage
If $xy$ is an extra edge, the two neighbor classes $Z_1,Z_2$ of $X$ are distinct from $X,Y$. At least one must be absent, since otherwise $x$ would have at least three neighbors in $G[C]$, including $y$. If $Z_\ell$ is absent, the remaining $k-2$ vertices avoid $X\cup Y\cup Z_\ell$. The available mass is at most $k-3+o(1)$. Summing the two restricted links in $G$ gives an upper bound, since overlap can only increase the sum. By Lemma~\ref{res:2.2},
\[
\begin{aligned}
 L&\le\sum_{\ell=1}^{2}L_{\{x,y\}}\bigl(V\setminus(X\cup Y\cup Z_\ell)\bigr)+o(F)\\
  &\le 2F\left(\frac{k-3+o(1)}{k-2}\right)^{k-2}+o(F)=(2/e+o(1))F.
\end{aligned}
\]
Here $(k-2)\log(1-(1+o(1))/(k-2))=-1+o(1)$ and $2/e<1$.

\smallskip
\noindent\emph{Admissible changes.}
In both cases $(L'-L)/F\ge 1-2/e-o(1)>0$ uniformly in the incorrect pair. Only sets containing both $x$ and $y$ are affected. Hence
\[
 F(G',a)-F(G,a)=a_xa_y(L'-L)>0.
\]
We need only $a_xa_y>0$, however small this product is. In the unrestricted problem this contradicts maximality.

In the triangle-free problem deleting an extra edge is always allowed. The same contradiction therefore rules out all extra edges in the original maximizer. Each class is independent, since any two of its vertices have a common neighbor in either neighboring class by Lemma~\ref{res:5.2}. Indeed, in a class of mass $1+o(1)$ they each miss only $o(1)$ mass. If adding a missing edge formed a triangle, the third vertex would have to belong to a third class adjacent in $Q$ to both endpoint classes, since there are no extra edges. This would give a triangle in $Q$. Hence adding the missing edge is allowed as well, again contradicting maximality.

\smallskip
\noindent\emph{The length and number of components.}
It remains to show that $Q$ is a single $k$-cycle. For $x\in X$, the cycles in $X$ contribute at most
\[
 \sum_{\substack{S\subseteq X\setminus\{x\}\\ |S|=k-1}}\prod_{y\in S}a_y
 \le\frac{\mu(X)^{k-1}}{(k-1)!}\le\frac{2^{k-1}}{(k-1)!}<1
\]
to $L_{\{x\}}$, since each product on the left occurs $(k-1)!$ times in the expansion of $\mu(X)^{k-1}$. As $L_{\{x\}}=F\ge1$, every class meets a cycle using more than one class. Since the classes are now modules and $C_k$ is prime, every induced $k$-cycle meeting more than one class meets each of those classes exactly once. It projects to a $k$-cycle in $Q$. As $Q$ is $2$-regular, this is a whole component. Thus every component has exactly $k$ vertices. By Lemma~\ref{res:5.1} the class masses are uniformly $1+o(1)$ and their sum is $k$, so there are $k+o(k)<2k$ classes. Hence $Q=C_k$, proving Proposition~\ref{res:2.1}.
\end{proof}

\section*{Declaration of AI use}
The authors used ChatGPT to assist with the research reported in this
paper and take full responsibility for its content.


\begin{thebibliography}{99}
\small
\setlength{\itemsep}{1.5pt}

\bibitem{b1}
J. Balogh, P. Hu, B. Lidický and F. Pfender, Maximum density of induced $5$-cycle is achieved by an iterated blow-up of $5$-cycle, \emph{European J. Combin.} \textbf{52} (2016), 47--58. \href{https://arxiv.org/abs/1411.4645}{\mbox{arXiv:1411.4645}}.

\bibitem{b2}
L. Bodnár, J. Gao, J. León, X. Liu, O. Pikhurko and S. Sun, The inducibility of $6$-vertex graphs, 2026. \href{https://arxiv.org/abs/2606.00290v4}{arXiv:2606.00290v4}.

\bibitem{b3}
A. T. Brandt, \emph{Computational Approaches in Graph Theory}, Ph.D. thesis, University of Colorado Denver, 2016. \href{https://digital.auraria.edu/works/publication-dissertation/1y5bb-fcs41}{Repository}.

\bibitem{b4}
M. J. Burgher Jr., \emph{On the Triangle-Free Inducibility of Paths, Applications of Flag Algebra}, Ph.D. thesis, University of Colorado Denver, 2025. \href{https://digital.auraria.edu/downloads/djhbw-vvf37/Burgher_ucdenver_0765N_11963.pdf}{Thesis}.

\bibitem{b5}
E. Cairncross, \emph{Inducibility and Subgraph Density Problems in Graphs}, Ph.D. thesis, University of Illinois Chicago, 2026. \href{https://ecairncr.github.io/dissertation_Cairncross.pdf}{Thesis}.

\bibitem{b6}
S. Y. Chan, K. Morgan and J. Ugon, Bounds on the inducibility of double loop graphs, 2022. \href{https://arxiv.org/abs/2202.00411v3}{arXiv:2202.00411v3}.

\bibitem{b7}
J. Fox, L. Sauermann and F. Wei, On the inducibility problem for random Cayley graphs of abelian groups with a few deleted vertices, \emph{Random Structures Algorithms} \textbf{59} (2021), 554--615. \href{https://arxiv.org/abs/1904.07682}{arXiv:1904.07682}.

\bibitem{b8}
A. Grzesik, On the maximum number of five-cycles in a triangle-free graph, \emph{J. Combin. Theory Ser. B} \textbf{102} (2012), 1061--1066. \href{https://arxiv.org/abs/1102.0962}{arXiv:1102.0962}.

\bibitem{b9}
A. Grzesik and B. Kielak, On the maximum number of odd cycles in graphs without smaller odd cycles, \emph{J. Graph Theory} \textbf{99} (2022), 240--246. \href{https://arxiv.org/abs/1806.09953v3}{arXiv:1806.09953v3}.

\bibitem{b10}
H. Hatami, J. Hladký, D. Král', S. Norine and A. Razborov, On the number of pentagons in triangle-free graphs, \emph{J. Combin. Theory Ser. A} \textbf{120} (2013), 722--732. \href{https://arxiv.org/abs/1102.1634}{arXiv:1102.1634}.

\bibitem{b11}
D. Hefetz and M. Tyomkyn, On the inducibility of cycles, \emph{J. Combin. Theory Ser. B} \textbf{133} (2018), 243--258. \href{https://arxiv.org/abs/1702.07342}{arXiv:1702.07342}.

\bibitem{b12}
D. Král', S. Norin and J. Volec, A bound on the inducibility of cycles, \emph{J. Combin. Theory Ser. A} \textbf{161} (2019), 359--363. \href{https://arxiv.org/abs/1801.01556}{arXiv:1801.01556}.

\bibitem{b13}
B. Lidický, C. Mattes and F. Pfender, $C_5$ is almost a fractalizer, \emph{J. Graph Theory} \textbf{104} (2023), 220--244. \href{https://arxiv.org/abs/2102.06773}{arXiv:2102.06773}.

\bibitem{b14}
N. Pippenger and M. C. Golumbic, The inducibility of graphs, \emph{J. Combin. Theory Ser. B} \textbf{19} (1975), 189--203. \href{https://doi.org/10.1016/0095-8956(75)90084-2}{doi:10.1016/0095-8956(75)90084-2}.

\bibitem{b15}
Y. Wang, X. Zhao and M. Lu, Edge version of the inducibility via the entropy method, \emph{Electron. J. Combin.} \textbf{33} (2026), no. 2, \href{https://doi.org/10.37236/14422}{\#P2.17}. \href{https://arxiv.org/abs/2509.17502}{arXiv:2509.17502}.

\bibitem{b16}
R. Yuster, On the exact maximum induced density of almost all graphs and their inducibility, \emph{J. Combin. Theory Ser. B} \textbf{136} (2019), 81--109. \href{https://arxiv.org/abs/1801.01047}{arXiv:1801.01047}.

\end{thebibliography}
\end{document}